\documentclass[11pt,a4paper]{article}
\usepackage[margin=1in]{geometry}

\usepackage{graphicx}
\usepackage{booktabs}
\usepackage{placeins}
\usepackage{amsmath,amssymb,amsfonts,amsthm}
\usepackage{flafter}
\usepackage{float}
\floatstyle{ruled}
\newfloat{algorithm}{tbp}{loa}
\floatname{algorithm}{Algorithm}
\usepackage{url}
\usepackage{bm}
\usepackage{tikz}
\usetikzlibrary{arrows.meta,calc,positioning}

\theoremstyle{plain}
\newtheorem{theorem}{Theorem}[section]
\newtheorem{lemma}[theorem]{Lemma}
\newtheorem{proposition}[theorem]{Proposition}

\theoremstyle{definition}

\theoremstyle{remark}

\numberwithin{equation}{section}

\newcommand{\R}{\mathbb{R}}
\newcommand{\OPT}{\operatorname{OPT}}

\begin{document}

\title{Exact polynomial-time algorithms for weighted partial \(k\)-means with individual exclusion costs}
\author{
Jiayi Yu \and Baisuo Jin
}

\date{
Department of Statistics and Finance\\
University of Science and Technology of China\\
Hefei 230026, China\\[0.5em]
\texttt{jyj1118@mail.ustc.edu.cn},
\texttt{jbs@ustc.edu.cn}
}

\maketitle

\begin{abstract}
Dupin and Nielsen \cite{DupinNielsen2023} established
polynomial-time solvability for one-dimensional unweighted
partial $k$-means, but left the computational complexity
of the weighted case as an open problem.
We resolve this question by developing exact
polynomial-time algorithms for a more general weighted
clustering problem, in which each observation is either
assigned to one of at most $K$ centers or excluded at an
individual cost, subject to prescribed lower and upper
bounds on the number of retained observations.
This framework also captures weighted least-squares
projection onto vectors with bounded support and a bounded
number of distinct nonzero entries, a formulation motivated
by categorical regression with unequal category frequencies.
Although the ordering property established by Dupin and
Nielsen enables an interval dynamic program, the computation
of optimal single-center interval costs remains
combinatorially nontrivial under unequal weights.
We overcome this difficulty by expressing retention gains as quadratic functions of the center and developing a direct scan based on their pairwise intersections. We further accelerate this algorithm through adjacent exchanges and a shared global intersection list, reducing the cost of computing all interval costs to $O(p^4)$ operations, where $p$ is the number of observations. Combined with the interval dynamic program, the resulting algorithm solves the overall problem in
$O(p^4+Kp^2U^2)$ operations, where $U$ is the upper
bound on the number of retained observations.
For rational input data, we further establish
polynomial bit-time solvability.

\end{abstract}

\begin{quote}
\small
\noindent\textbf{Keywords:} global optimization; weighted clustering;
partial $k$-means; sparse fusion; cardinality constraints; dynamic programming.

\medskip
\noindent\textbf{Mathematics Subject Classification (2020):}
90C27, 90C26, 68Q25, 90C39.
\end{quote}

\section{Introduction}
\label{sec:introduction}

The minimum sum-of-squares clustering (MSSC) problem seeks a partition
of observations into a prescribed number of clusters by minimizing the
sum of squared distances to their centers. Although the general
Euclidean problem is NP-hard \cite{AloiseEtAl2009}, exact optimization
methods have been developed, including column generation and
semidefinite-programming-based branch-and-bound
\cite{AloiseHansenLiberti2012,PiccialliSudosoWiegele2022}. In one
dimension, an optimal clustering can be represented by a partition of
the sorted observations into consecutive intervals. This property
underlies classical weighted grouping and exact dynamic-programming
algorithms for univariate clustering
\cite{Fisher1958,WangSong2011,NielsenNock2014,SongZhong2020}.

Allowing observations to be excluded changes this structure, since the
retained observations must be selected jointly with the cluster centers.
Clustering with outliers has been studied through facility-location
formulations and approximation algorithms
\cite{CharikarEtAl2001,GrunauRozhon2022,AgrawalEtAl2023}.
Dupin and Nielsen \cite{DupinNielsen2023} establish polynomial-time
solvability of one-dimensional unweighted partial MSSC. For unequal
positive weights, they establish a weaker ordering property, but leave
the complexity of the one-dimensional weighted problem open. Although
retained observations assigned to the same center remain consecutive
in the retained sequence, they need not be consecutive in the original
ordering. The central difficulty is therefore to select an optimal
subset of a prescribed size within an interval and fit it with one
center.

A related optimization problem arises in categorical regression, where
one seeks both sparse coefficients and groups of equal coefficients.
Examples include $L_0$-Fusion \cite{WangEtAl2024} and nonconvex fusion
methods for categorical predictors \cite{StokellShahTibshirani2021,BehdinEtAl2026}.
Exact and screened algorithms for Euclidean projection
under $\ell_0$-fusion constraints have been developed
in \cite{YuJin2026}. In this paper, we consider the
weighted generalization of this projection problem. When the projection is weighted, as motivated by unequal categorical-level
frequencies, the same difficulty of selecting nonconsecutive observations
arises. These problems motivate a unified model with positive observation
weights, individual exclusion costs, and bounds on the number of retained
observations.

The problem of selecting observations for a single center can be formulated as a convex matroid optimization problem \cite{Onn2003}. This provides a general polynomial-time algorithm, as detailed in Appendix~\ref{app:convex-matroid}. Our approach
instead exploits the quadratic structure of the one-dimensional problem
and yields sharper operation bounds. The main contributions are as follows.
First, we formulate a common model for weighted partial $k$-means and
weighted $\ell_0$-fusion projection and establish an exact interval
dynamic program. Second, we develop a direct scan based on intersections
of quadratic retention gains, which computes the optimal single-center
costs for all retention counts without enumerating subsets. Third, we
accelerate this scan by updating adjacent ranks within each interval and
sharing the sorted intersection list across intervals. For $p$ observations,
these two accelerations reduce the cost of computing the full interval-cost
table to $O(p^4)$ operations. The resulting algorithm establishes polynomial-time solvability of weighted partial $k$-means with the numbers
of centers and exclusions as part of the input.

Section~\ref{sec:formulation} introduces the model and its two special
cases. Section~\ref{sec:dp} develops the interval dynamic program.
Sections~\ref{sec:exact-scan}--\ref{sec:complexity} present the three
algorithms and establish their complexity bounds.
Section~\ref{sec:numerical-experiments} reports numerical experiments,
and Section~\ref{sec:conclusion} concludes.

\section{Problem formulation}
\label{sec:formulation}

Let $[p]=\{1,\ldots,p\}$, and let $v_1\le\cdots\le v_p$ be the
ordered observations with positive weights $w_i$. Each observation $i$
has an individual exclusion cost $a_i\in\R$. Let $S\subseteq[p]$
be the set of retained observations, let $c_1,\ldots,c_K$ be the
available centers, and let $L$ and $U$ be lower and upper bounds on
the number of retained observations. We consider the problem
\begin{equation}
\label{eq:unified-P}
\begin{aligned}
\min_{S\subseteq[p],\,c_1,\ldots,c_K\in\R}
&\quad \sum_{i\in S}w_i\min_{1\le k\le K}(v_i-c_k)^2
       +\sum_{i\notin S}a_i\\
\text{subject to}&\quad L\le |S|\le U.
\end{aligned}
\tag{P}
\end{equation}
Here $1\le K\le p$ and $0\le L\le U\le p$ are integers. Unused centers are allowed. We allow negative exclusion costs as well. The ordering of the
observations is without loss of generality, since their weights and exclusion costs can be permuted accordingly.

\subsection{Example 1: Weighted partial $k$-means}

Given an upper bound $M$ on the number of exclusions, the one-dimensional
weighted partial $k$-means problem is
\begin{equation}
\label{eq:partial-kmeans}
\begin{aligned}
\min_{S\subseteq[p],\,c_1,\ldots,c_K\in\R}
&\quad \sum_{i\in S}w_i\min_{1\le k\le K}(v_i-c_k)^2\\
\text{subject to}&\quad |S|\ge p-M.
\end{aligned}
\end{equation}

\begin{proposition}[Weighted partial clustering]
\label{cor:weighted-partial-clustering}
Problem~\eqref{eq:partial-kmeans} is equivalent to (P) with
$a_i=0$, $L=p-M$, and $U=p$. For exactly $M$ exclusions, set
$L=U=p-M$. If exactly $K$ nonempty clusters are required, replace
$L$ with $\max\{L,K\}$, provided that the resulting bounds are feasible.
\end{proposition}
\begin{proof}
The first two equivalences follow by substitution. For the exactly-$K$
formulation, any feasible partition into fewer than $K$ nonempty clusters
can be split into $K$ nonempty clusters because $|S|\ge K$. Assigning the
original center to each split piece preserves the cost, and refitting
can only decrease it. Conversely, a partition into exactly $K$ nonempty
clusters is feasible for the at-most-$K$ formulation with $|S|\ge K$.
Thus the optimal values coincide.
\end{proof}

\subsection{Example 2: Weighted $\ell_0$-fusion projection}

For $u\in\R^p$, let $K_+(u)$ denote the number of distinct nonzero
values among its coordinates. Given integers $0\le r,s\le p$, define
\begin{equation}
\label{eq:CrK}
\mathcal C_{r,s}=\{u\in\R^p:\|u\|_0\le r,\ K_+(u)\le s\}.
\end{equation}
The weighted $\ell_0$-fusion projection problem is
\begin{equation}
\label{eq:weighted-l0-fusion-projection}
\min_{u\in\mathcal C_{r,s}}\sum_{i=1}^p w_i(u_i-v_i)^2.
\end{equation}
For equal weights, this is equivalent to the Euclidean
projection considered in \cite{YuJin2026}. Unequal weights arise
naturally under one-hot encoding: if a categorical predictor has $p$
observed levels, the block least-squares loss, up to an additive constant,
is
\[
\frac12\sum_{i=1}^p n_i(\beta_i-\bar y_i)^2,
\]
where $n_i$ is the frequency of level $i$ and $\bar y_i$ is the mean
partial residual within that level. Imposing sparsity and fusion
constraints on the block coefficients yields
\eqref{eq:weighted-l0-fusion-projection} with $w_i=n_i$ and $v_i=\bar y_i$,
after sorting the level means. Related penalized formulations appear in
\cite{BehdinEtAl2026}. The present model uses hard constraints rather
than penalties to control sparsity and the number of distinct nonzero
fitted values.

\begin{proposition}[Weighted sparse-fusion projection]
\label{cor:weighted-sparse-fusion}
For $s\ge1$, problem~\eqref{eq:weighted-l0-fusion-projection} is
equivalent to (P) with $a_i=w_iv_i^2$, $L=0$, $U=r$, and $K=s$.
For $s=0$, the zero vector is the only feasible solution.
\end{proposition}
\begin{proof}
Given any feasible vector $u$, take $S$ to be its support and use its
distinct nonzero values as centers, padding with unused centers if
necessary. The nearest-center loss on $S$ is no greater than the
projection loss on $S$, while the exclusion costs equal the projection
loss off $S$. Conversely, for any feasible solution of (P), set $u_i=0$
for $i\notin S$ and assign each $i\in S$ to a nearest center. Then
$\|u\|_0\le |S|\le r$ and $K_+(u)\le s$, and its projection objective
is exactly the objective in (P). The two optimal values therefore
coincide, and an optimal solution of (P) yields an optimal projection.
\end{proof}

Both special cases are thus covered by a single model. We next establish an interval dynamic programming formulation for problem~(P).

\section{Interval dynamic programming}\label{sec:dp}

We begin by establishing the ordering structure that makes an interval
dynamic program possible. In ordinary one-dimensional clustering,
observations assigned to the same center form a consecutive block in
the original ordering. When observations are allowed to be excluded, this stronger property may fail: excluded observations can lie between retained observations assigned to the same center. Nevertheless, a
weaker monotonicity property survives. Specifically, the fitted values
of retained observations are nondecreasing along the original ordering.
This property is sufficient to construct an interval partition of the
original index set and derive an exact dynamic program.

\subsection{Contiguity may fail, but retained fitted values are ordered}

The stronger contiguity property is not guaranteed under arbitrary positive weights, as the following simple example demonstrates. Consider problem~\eqref{eq:weighted-l0-fusion-projection} with
\[
\bm v=(2,\tfrac52,3)^\top,\qquad
\bm w=(10,1,10)^\top,\qquad r=2,\quad s=1.
\]
Its unique optimal fitted vector is
\[
\bm\eta^\star=(\tfrac52,0,\tfrac52)^\top,
\]
with objective value $45/4$. Indeed, retaining the first and
third observations yields this value, whereas retaining the
first two or the last two gives, respectively,
$90+5/22$ or $40+5/22$; retaining fewer observations is
also more costly. Thus two observations fitted by the same
nonzero center need not be adjacent in the original ordering.

The same obstruction occurs in weighted partial $k$-means. Consider
\[
\bm v=(0,1,2,3)^\top,\qquad
\bm w=(1,10,10,2)^\top,
\]
with one center and exactly three retained observations.
The unique optimal solution retains observations
$\{0,2,3\}$ and excludes observation $1$.
Thus, the retained observations assigned to the same
center need not be consecutive in the original ordering.

A weaker ordering property nevertheless survives under
arbitrary exclusion costs and positive observation weights.
Consider any feasible retained set $S$ and any collection
of centers in (P). Assign each retained observation to a
nearest center, breaking ties in favor of the smaller center,
and denote its fitted value by $\eta_i$. For notational
convenience, set $\eta_i=0$ for $i\notin S$, and let
$\bm\eta=(\eta_1,\ldots,\eta_p)^\top$.

This convention is used only to define the fitted vector;
the exclusion costs $\sum_{i\notin S}a_i$ in (P) remain
unchanged. Moreover, a retained observation may also be
assigned to a center at zero. Thus, the retained set $S$
must be tracked separately from the fitted vector.

\begin{lemma}[Monotonicity of nearest-center assignments]
\label{lem:noncrossing-retained}
Suppose that
$v_1\le\cdots\le v_p$.
For any retained set $S\subseteq[p]$ and
any collection of centers, assign each retained
observation to a nearest center, breaking ties
in favor of the smaller center. Let $\eta_i$
denote the resulting fitted value for $i\in S$.
Then
\begin{equation}
\label{eq:retained-monotonicity}
i<j,\quad i,j\in S
\quad\Longrightarrow\quad
\eta_i\le\eta_j.
\end{equation}
In particular, every optimal solution of (P) admits such
a nondecreasing assignment.
\end{lemma}

\begin{proof}
Suppose that $i<j$ and $i,j\in S$, but
$\eta_i>\eta_j$. Because both fitted values are available
centers and each retained observation is assigned to a nearest
center,
\[
|v_i-\eta_i|\le|v_i-\eta_j|,
\qquad
|v_j-\eta_j|\le|v_j-\eta_i|.
\]
Since $\eta_i>\eta_j$, these inequalities imply
\[
v_i\ge\frac{\eta_i+\eta_j}{2}
\ge v_j.
\]
But $i<j$ implies $v_i\le v_j$. Equality must therefore
hold throughout. In that case $v_i$ is equally close to
$\eta_i$ and the smaller center $\eta_j$, contradicting
the tie-breaking rule. Hence $\eta_i\le\eta_j$.
\end{proof}

For integers $1\le a\le b\le p$, we use $[a,b]$
to denote the index interval $\{a,a+1,\ldots,b\}$.
The monotonicity established above allows us to partition
$[p]$ into index intervals according to the fitted values
of the retained observations.

For a nonempty retained set $S$, let
$\mu_1<\cdots<\mu_q$ be its distinct fitted values,
and define
\[
S_\ell=\{i\in S:\eta_i=\mu_\ell\},
\qquad \ell=1,\ldots,q.
\]
By monotonicity, these groups satisfy
\[
\max S_\ell<\min S_{\ell+1},
\qquad \ell=1,\ldots,q-1.
\]
We can therefore define integer boundaries by
\[
b_0=0,\qquad
b_\ell=\max S_\ell\quad(1\le\ell<q),
\qquad b_q=p.
\]
These boundaries satisfy $0=b_0<b_1<\cdots<b_q=p$
and induce a partition of $[p]$ into the index intervals
\[
I_\ell=[b_{\ell-1}+1,b_\ell],
\qquad \ell=1,\ldots,q.
\]
By construction,
\[
I_\ell\cap S=S_\ell,
\qquad \ell=1,\ldots,q.
\]
Thus, each index interval contains exactly one group of
retained observations sharing a common fitted value,
together with any excluded observations in that interval.
This partition provides the basis for the interval
dynamic program developed below.
\subsection{Dynamic programming over original-index intervals}

For each integer $1\le t\le b-a+1$, define $H_{a,b}(t)$ as the minimum cost of retaining exactly $t$ observations
from $[a,b]$ and fitting them with a common center:
\begin{equation}
\label{eq:interval-cost}
H_{a,b}(t)
=\min_{\substack{T\subseteq\{a,\ldots,b\}\\|T|=t}}
\min_{c\in\mathbb R}
\left\{
\sum_{i\in T}w_i(v_i-c)^2
+\sum_{i\in\{a,\ldots,b\}\setminus T}a_i
\right\}.
\end{equation}

Let $D(j,k,t)$ be the minimum cost for the first $j$
observations using exactly $k$ nonempty one-center intervals
and retaining exactly $t$ observations. These intervals cover the prefix,
and each contains at least one retained observation. Set
\begin{equation}
\label{eq:dp-initialization}
D(0,0,0)=0,\qquad
D(j,k,t)=+\infty\quad\text{for impossible states}.
\end{equation}
If the last interval is $[a,j]$ and it contains $h$
retained observations, the preceding $a-1$ observations must
use $k-1$ nonempty intervals and retain $t-h$ observations.
Therefore
\begin{equation}
\label{eq:dp-recurrence}
D(j,k,t)
=\min_{\substack{1\le a\le j\\
                  1\le h\le\min\{t,j-a+1\}}}
\left\{D(a-1,k-1,t-h)+H_{a,j}(h)\right\}.
\end{equation}
For a nonempty retained set, the final value is
\begin{equation}
\label{eq:dp-final}
D_+^\star
=\min_{\substack{L\le t\le U\\
                  1\le k\le\min\{K,t\}}}D(p,k,t),
\end{equation}
where a minimum over an empty index set is $+\infty$.

\begin{proposition}[Correctness of the interval dynamic program]
\label{prop:dp-correctness}
The value $D_+^\star$ equals the optimal value of (P)
restricted to nonempty retained sets. Hence
\[
\OPT=
\begin{cases}
D_+^\star,&L\ge1,\\[1mm]
\min\bigl\{\sum_{i=1}^p a_i,\,D_+^\star\bigr\},&L=0.
\end{cases}
\]
\end{proposition}

\begin{proof}
Any finite DP solution specifies at most $K$ centers and a
feasible retained set. Allowing each retained observation to
choose its nearest center cannot increase its cost, so the
optimal value of (P), restricted to nonempty retained sets,
is no larger than $D_+^\star$.

Conversely, start from an optimal solution of (P) with a
nonempty retained set and use nearest-center assignments.
Lemma~\ref{lem:noncrossing-retained} permits a partition into
consecutive original-index intervals, each containing one
nonempty retained group. For each interval, the definition of
$H_{a,b}(t)$ gives a cost no larger than that of the
corresponding group. These intervals form a feasible DP
solution, establishing the reverse inequality. If $L=0$,
we also compare with the empty retained set, whose cost is
$\sum_{i=1}^p a_i$.
\end{proof}

For $k=0$, only the empty prefix with $t=0$ is a finite state.
The separate empty-set term in Proposition~\ref{prop:dp-correctness}
covers $U=0$ as well.

The dynamic program is exact once the interval costs
$H_{a,b}(t)$ are available. Computing these costs is the
remaining challenge: each still involves choosing an
arbitrary subset within an interval. We resolve this
combinatorial subproblem in the next section.

\section{Direct scan}
\label{sec:exact-scan}

The dynamic program reduces the global problem to
single-center subproblems, but directly evaluating
$H_{a,b}(t)$ would require searching over many retained
subsets. We show that each interval cost can instead be
computed by exploiting the one-dimensional structure of
the retention gains.

\subsection{From subset selection to quadratic gain rankings}
\label{subsec:gain-rankings}

Fix an original-index interval $[a,b]$, with
$m=b-a+1$, and write
$A_{a,b}=\sum_{i=a}^b a_i$ for the cost of excluding
all observations in the interval. For any nonempty subset
$T\subseteq[a,b]$, its optimal common center is the weighted
mean
\[
\bar v_{w,T}=\frac{\sum_{i\in T}w_iv_i}{\sum_{i\in T}w_i}.
\]
Completing the square gives
\begin{equation}
\label{eq:weighted-centering}
\min_{c\in\mathbb R}\sum_{i\in T}w_i(v_i-c)^2
=\sum_{i\in T}w_iv_i^2
-\frac{\bigl(\sum_{i\in T}w_iv_i\bigr)^2}
       {\sum_{i\in T}w_i}.
\end{equation}

The cost of excluding observation $i$ is $a_i$, whereas
retaining it at center $c$ costs $w_i(v_i-c)^2$. Their
difference defines the \emph{retention gain}
\begin{equation}
\label{eq:retention-gain}
G_i(c):=a_i-w_i(v_i-c)^2.
\end{equation}
Thus, for a fixed retained subset, its interval cost is the
all-excluded baseline $A_{a,b}$ minus the total retention
gain attainable by a common center. By
\eqref{eq:interval-cost}, we obtain
\begin{align}
H_{a,b}(t)
&=A_{a,b}-
\max_{\substack{T\subseteq\{a,\ldots,b\}\\|T|=t}}
\max_{c\in\mathbb R}\sum_{i\in T}G_i(c)\notag\\
&=A_{a,b}-
\max_{c\in\mathbb R}
\max_{\substack{T\subseteq\{a,\ldots,b\}\\|T|=t}}
\sum_{i\in T}G_i(c).
\label{eq:interval-double-max}
\end{align}
The two maximizations can be interchanged because the
feasible choices of $T$ and $c$ are independent. For a
fixed center, the inner maximum therefore selects the $t$
largest values among $G_a(c),\ldots,G_b(c)$.

Write these values in descending order as
$G_{[1]}(c)\ge\cdots\ge G_{[m]}(c)$, using a fixed
index-based rule to break ties. For each $t$, the first
$t$ indices in this ordering form the \emph{top-$t$ set},
or the $t$-prefix of the ranking; the sum of their gains
is the \emph{top-$t$ gain sum}. By \eqref{eq:weighted-centering},
the maximizing center for any nonempty subset
$T\subseteq\{a,\ldots,b\}$ is its weighted mean
$c_T^\star=\bar v_{w,T}$. Since $w_i>0$ and
$v_a\le v_i\le v_b$ for all $i\in\{a,\ldots,b\}$,
we have $c_T^\star\in[v_a,v_b]$. We can therefore
restrict the center domain and obtain
\begin{equation}
\label{eq:interval-top-gain}
H_{a,b}(t)
=A_{a,b}-\max_{c\in[v_a,v_b]}
\sum_{j=1}^tG_{[j]}(c).
\end{equation}
The subset-selection problem has thus been reduced to
maximizing the sum of the $t$ largest gain functions.
What remains is to determine how their ordering changes
as the center $c$ varies.

\subsection{Pairwise intersections and ranking intervals}
\label{subsec:intersection-terminology}

Each retention gain is a concave quadratic:
\[
G_i(c)=-w_ic^2+2w_iv_ic+(a_i-w_iv_i^2).
\]
For a pair of nonidentical gain functions, define
\[
D_{ij}(c):=G_i(c)-G_j(c).
\]
An intersection coordinate of $G_i$ and $G_j$ is a real
root of $D_{ij}(c)=0$, or equivalently a real solution of
\begin{equation}
\label{eq:pairwise-intersection-equation}
(w_i-w_j)c^2
-2(w_iv_i-w_jv_j)c
+(w_iv_i^2-w_jv_j^2-a_i+a_j)=0.
\end{equation}
Since $D_{ij}$ is a nonzero polynomial of degree at most
two, each pair of nonidentical gain functions has at most two intersection coordinates. If two gain functions are identical, they have the same value for every $c$. We therefore do not compute intersections between them. Their relative order is determined by their indices and remains fixed.

For an index interval $[a,b]$ with $v_a<v_b$,
collect all distinct intersection coordinates in
$(v_a,v_b)$ and sort them together with the two
endpoints to obtain
\begin{equation}
\label{eq:ranking-interval-partition}
v_a=\tau_0<\tau_1<\cdots<\tau_J=v_b.
\end{equation}
We call the open intervals $(\tau_{q-1},\tau_q)$,
$q=1,\ldots,J$, \emph{ranking intervals}.
The ordering of the gain functions remains unchanged
within each ranking interval.

Several pairs of gain functions may intersect at the
same coordinate, and the ordering of the gains need
not change across every intersection. Neither case
requires special treatment in the direct scan.
We only use the distinct intersection coordinates
to partition the center domain and sort the gain
functions independently on each ranking interval. Each pair of nonidentical gains contributes at most two
intersection coordinates. Hence,
\[
J\le 2\binom{m}{2}+1
=m(m-1)+1=O(m^2).
\]

\subsection{Exact optimization on each ranking interval}
\label{subsec:direct-scan-intervals}

Consider a ranking interval $(\tau_{q-1},\tau_q)$ and
let $\mathcal T_{q,t}$ be the set of indices of its $t$
largest gains. On this interval, the top-$t$ gain sum is
the concave quadratic
\begin{equation}
\label{eq:baseline-top-t}
\sum_{i\in\mathcal T_{q,t}}G_i(c)
=-W_{q,t}c^2+2B_{q,t}c+C_{q,t},
\end{equation}
where
\begin{equation}
\label{eq:baseline-coefficients}
\begin{aligned}
W_{q,t}&=\sum_{i\in\mathcal T_{q,t}}w_i,\\
B_{q,t}&=\sum_{i\in\mathcal T_{q,t}}w_iv_i,\\
C_{q,t}&=\sum_{i\in\mathcal T_{q,t}}(a_i-w_iv_i^2).
\end{aligned}
\end{equation}
Since $W_{q,t}>0$, its unconstrained maximizer is the
weighted mean $B_{q,t}/W_{q,t}$. Its maximizer over the
closed ranking interval is the \emph{clipped weighted mean}
\begin{equation}
\label{eq:baseline-clipped-center}
\widehat c_{q,t}
=\min\left\{\tau_q,
   \max\left\{\tau_{q-1},\frac{B_{q,t}}{W_{q,t}}\right\}
 \right\}.
\end{equation}
Although the top-$t$ set can change at an intersection
point, the sum of the $t$ largest gains is continuous.
Thus, the quadratic from either neighboring ranking
interval gives the correct value at their common endpoint.

\begin{proposition}[Exact computation of an interval cost]
\label{prop:baseline-exact-scan}
If $v_a<v_b$, then for every $t=1,\ldots,m$,
\begin{equation}
\label{eq:baseline-H-formula}
H_{a,b}(t)
=A_{a,b}-\max_{1\le q\le J}
\left\{
-W_{q,t}\widehat c_{q,t}^{\,2}
+2B_{q,t}\widehat c_{q,t}+C_{q,t}
\right\}.
\end{equation}
If $v_a=v_b$, the same interval costs are obtained by
retaining the $t$ observations with the largest
exclusion costs $a_i$.
\end{proposition}

\begin{proof}
By \eqref{eq:interval-top-gain}, we must maximize the sum
of the $t$ largest gains over $[v_a,v_b]$. The preceding
subsection identifies a fixed quadratic expression on
each ranking interval. Its maximum over the closure of
that interval is attained at the clipped weighted mean
\eqref{eq:baseline-clipped-center}, and continuity covers
the intersection points as well. Comparing these finitely
many maxima proves \eqref{eq:baseline-H-formula}.
If $v_a=v_b$, fitting retained observations at the common
value incurs zero loss, so one simply chooses the $t$
largest exclusion costs to be saved.
\end{proof}

\begin{algorithm}[tbp]
\caption{Direct scan on $[a,b]$ for all retention counts}
\label{alg:baseline-scan}
\begin{enumerate}
\item Compute $A_{a,b}$. If $v_a=v_b$, sort the exclusion
costs and return $A_{a,b}$ minus each successive prefix sum,
with realizing center $v_a$.
\item Generate all distinct interior intersection
coordinates from \eqref{eq:pairwise-intersection-equation},
sort them together with $v_a,v_b$, and initialize
$M_t=-\infty$ for $1\le t\le m$.
\item On each open ranking interval, sort the gains at an
interior point. Accumulate the prefix coefficients in
\eqref{eq:baseline-coefficients}. For every $t$, use
\eqref{eq:baseline-clipped-center} to maximize the
top-$t$ quadratic over the closed ranking interval and
update $M_t$, recording a maximizing center whenever the best value
is improved.
\item Return $H_{a,b}(t)=A_{a,b}-M_t$ and a realizing center for
$1\le t\le m$.
\end{enumerate}
\end{algorithm}

\begin{proposition}[Complexity of the direct scan]
\label{prop:baseline-complexity}
For an original-index interval of length $m$,
Algorithm~\ref{alg:baseline-scan} computes all $m$ costs in
\[
O(m^3\log(2m))
\]
arithmetic operations and exact comparisons, including
quadratic-root operations.
\end{proposition}

\begin{proof}
There are $O(m^2)$ pairwise intersection records, which
can be generated and sorted in $O(m^2\log(2m))$ operations
under the stated computation model. The corresponding
intersection coordinates divide the center domain into
$O(m^2)$ ranking intervals. In each interval, sorting the
$m$ gains takes $O(m\log(2m))$ operations; computing all
prefix coefficients and their constrained quadratic
maxima takes another $O(m)$. The total is therefore
\[
O(m^2\log(2m))+O(m^2)\,O(m\log(2m))
=O(m^3\log(2m)).
\]
The case $v_a=v_b$ takes only $O(m\log(2m))$ time.
\end{proof}

A convex matroid reformulation of the fixed-retention-count
subproblem, together with the corresponding generic
$O(m^5\log(2m))$ complexity bound, is given in
Appendix~\ref{app:convex-matroid}.

This direct scan establishes polynomial-time computation of
all single-center interval costs without enumerating retained subsets. The next section exploits the structure of pairwise and simultaneous intersections to update the ranking through adjacent exchanges, avoiding a full re-sort on every ranking interval.

\section{Accelerated scan through adjacent exchanges}
\label{sec:accelerated-scan}

The direct scan sorts all $m$ gains on each ranking interval.
However, the rankings on two consecutive intervals differ only
in the relative order of gains that intersect at their common
endpoint. We exploit this fact in two steps. First, we update the
ranking by adjacent exchanges instead of sorting all gains again.
Second, we show that each exchange changes only one top-$t$ sum.
Together, these observations allow us to compute all retention
counts in a single scan of the ordered intersections.

\subsection{Ranking updates at intersections}
\label{subsec:adjacent-crossings}

Fix an index interval $[a,b]$ with $v_a<v_b$ and
$m=b-a+1$. For each intersection coordinate $x\in(v_a,v_b)$
of two nonidentical gains $G_i$ and $G_j$, store a record
$(x,i,j)$. We call this an \emph{intersection record}.
Sort the records by $x$ and process all records at the same
coordinate together.

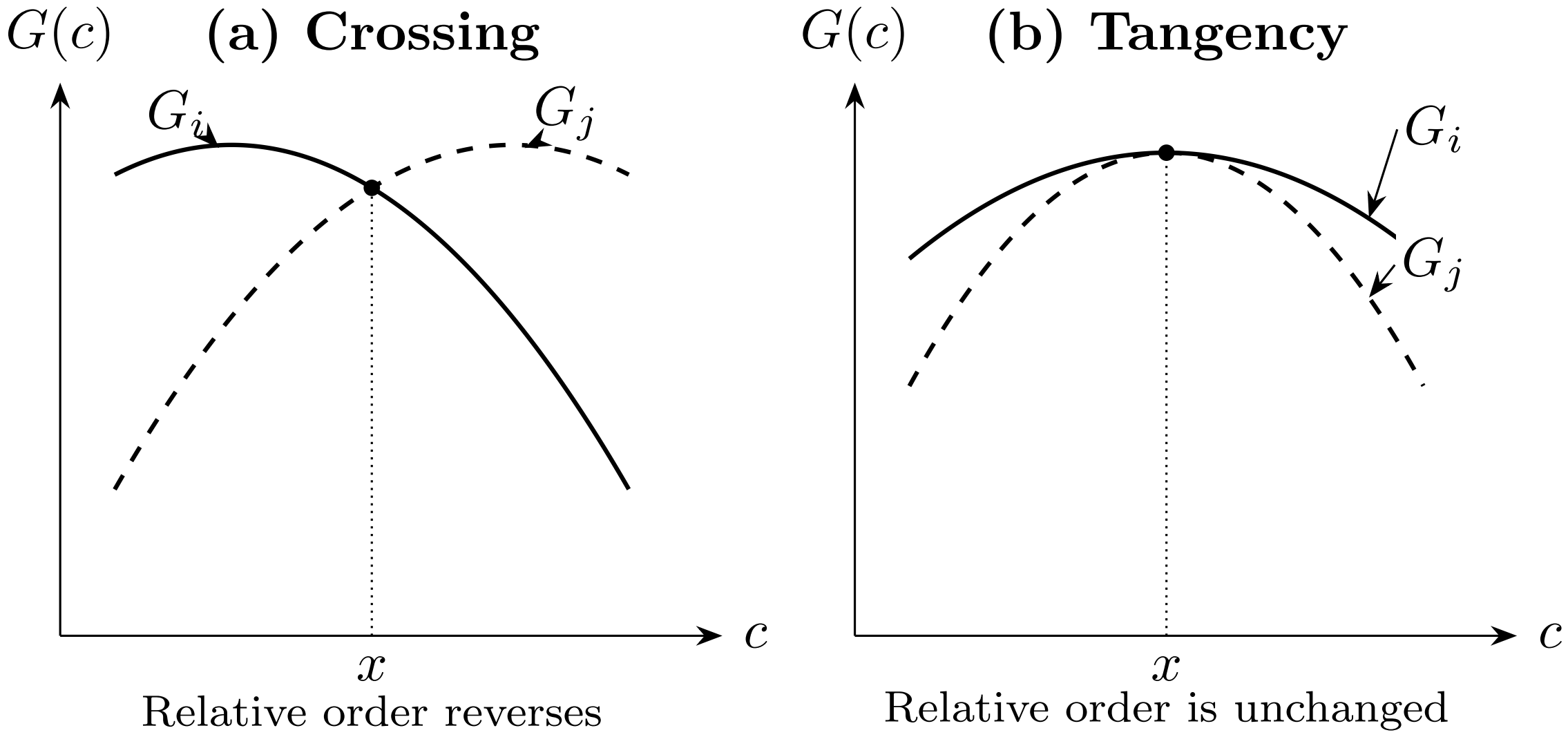
\begin{figure}[tbp]
\centering
\resizebox{0.96\textwidth}{!}{%
\begin{tikzpicture}[>=Stealth,font=\small]
\begin{scope}
  \draw[->] (0,0) -- (4.25,0) node[right] {$c$};
  \draw[->] (0,0) -- (0,3.55) node[above] {$G(c)$};
  \draw[thick,domain=0.35:3.65,samples=120,smooth,variable=\x]
    plot ({\x},{3.15-0.34*(\x-1.1)*(\x-1.1)});
  \draw[thick,dashed,domain=0.35:3.65,samples=120,smooth,variable=\x]
    plot ({\x},{3.15-0.34*(\x-2.9)*(\x-2.9)});
  \draw[densely dotted] (2,0) -- (2,2.8746);
  \fill (2,2.8746) circle (1.5pt);
  \node[below] at (2,0) {$x$};
  \node[fill=white,inner sep=1pt] (gi-cross) at (0.75,3.35) {$G_i$};
  \draw[->,thin] (gi-cross.south east) -- (1.02,3.13);
  \node[fill=white,inner sep=1pt] (gj-cross) at (3.25,3.35) {$G_j$};
  \draw[->,thin] (gj-cross.south west) -- (2.98,3.13);
  \node[font=\small\bfseries] at (2,3.85) {(a) Crossing};
  \node[font=\scriptsize] at (2,-0.48) {Relative order reverses};
\end{scope}

\begin{scope}[xshift=5.1cm]
  \draw[->] (0,0) -- (4.25,0) node[right] {$c$};
  \draw[->] (0,0) -- (0,3.55) node[above] {$G(c)$};
  \draw[thick,domain=0.35:3.65,samples=120,smooth,variable=\x]
    plot ({\x},{3.10-0.25*(\x-2)*(\x-2)});
  \draw[thick,dashed,domain=0.35:3.65,samples=120,smooth,variable=\x]
    plot ({\x},{3.10-0.55*(\x-2)*(\x-2)});
  \draw[densely dotted] (2,0) -- (2,3.10);
  \fill (2,3.10) circle (1.5pt);
  \node[below] at (2,0) {$x$};
  \node[fill=white,inner sep=1pt] (gi-tan) at (3.72,3.25) {$G_i$};
  \draw[->,thin] (gi-tan.west) -- (3.30,2.68);
  \node[fill=white,inner sep=1pt] (gj-tan) at (3.72,2.38) {$G_j$};
  \draw[->,thin] (gj-tan.west) -- (3.30,2.17);
  \node[font=\small\bfseries] at (2,3.85) {(b) Tangency};
  \node[font=\scriptsize] at (2,-0.48) {Relative order is unchanged};
\end{scope}
\end{tikzpicture}%
}
\caption{Pairwise intersections of quadratic retention gains.
At a crossing, the difference of the two gains has a
simple root and their relative order reverses. At a tangency,
the difference has a double root and their relative order is
unchanged.}
\label{fig:gain-intersections}
\end{figure}

Suppose that $G_i(x)=G_j(x)$ and $G_i\not\equiv G_j$.
Recall that $D_{ij}=G_i-G_j$. Since the gains are quadratic,
for $h>0$ we have
\begin{align}
G_i(x+h)-G_j(x+h)
&=hD_{ij}'(x)-(w_i-w_j)h^2,
\label{eq:right-difference-expansion}\\
G_i(x-h)-G_j(x-h)
&=-hD_{ij}'(x)-(w_i-w_j)h^2.
\label{eq:left-difference-expansion}
\end{align}
If $D_{ij}'(x)\ne0$, these differences have opposite signs
for sufficiently small $h$. We call this a \emph{crossing}:
the two gains reverse their relative order at $x$.
If $D_{ij}'(x)=0$, the differences have the same sign,
and the gains retain their relative order. We call this a
\emph{tangency}. Figure~\ref{fig:gain-intersections}
illustrates the two cases. Identical gains always retain
their fixed order by index.

At a given coordinate $x$, several gains may have the same
value. For a common gain value $y$, define the \emph{tied block}
\[
\mathcal B_y(x)=\{i\in[a,b]:G_i(x)=y\}.
\]
Only blocks containing at least two nonidentical gain functions
need to be processed. Distinct blocks at $x$ can be handled
independently. A block may contain both crossing pairs and
pairs whose relative order is unchanged.

\begin{figure}[tbp]
\centering
\begin{tikzpicture}[>=Stealth, font=\small, x=2.65cm,y=0.65cm]
  \draw[->] (-1.28,-1.35) -- (1.4,-1.35) node[right] {$c$};
  \draw[->] (-1.28,-1.35) -- (-1.28,4.55) node[above] {$G(c)$};
  \draw[densely dotted] (0,-1.35) -- (0,3);
  \node[below] at (0,-1.35) {$x=0$};
  \draw[thick,domain=-1:1,samples=100] plot (\x,{3+2*\x-\x*\x});
  \draw[thick,dashed,domain=-1:1,samples=100] plot (\x,{3+2*\x-2*\x*\x});
  \draw[thick,domain=-1:1,samples=100] plot (\x,{3-2*\x-\x*\x});
  \draw[thick,dashed,domain=-1:1,samples=100] plot (\x,{3-2*\x-2*\x*\x});
  \fill (0,3) circle (1.5pt);
  \node[left] at (-1,4) {$G_3$};
  \node[left] at (-1,3) {$G_4$};
  \node[left] at (-1,0) {$G_1$};
  \node[left] at (-1,-1) {$G_2$};
  \node[right] at (1,4) {$G_1$};
  \node[right] at (1,3) {$G_2$};
  \node[right] at (1,0) {$G_3$};
  \node[right] at (1,-1) {$G_4$};
\end{tikzpicture}

\smallskip
{\small
\begin{tabular}{@{}ll@{}}
Ranking to the left: & $3\;4\;1\;2$ \\
Adjacent exchanges: & $3\;1\;4\;2\ \to\ 1\;3\;4\;2\ \to\ 1\;3\;2\;4$ \\
Ranking to the right: & $1\;2\;3\;4$
\end{tabular}}
\caption{Four gains meet at a common coordinate. Here
$G_1(c)=3+2c-c^2$, $G_2(c)=3+2c-2c^2$,
$G_3(c)=3-2c-c^2$, and $G_4(c)=3-2c-2c^2$.
The pairs $(1,2)$ and $(3,4)$ preserve their relative orders,
whereas the four pairs with one index from each of these two
pairs reverse their orders. Insertion sort transforms the left
ranking into the right ranking by exchanging each crossing pair
exactly once.}
\label{fig:multiple-intersection-example}
\end{figure}
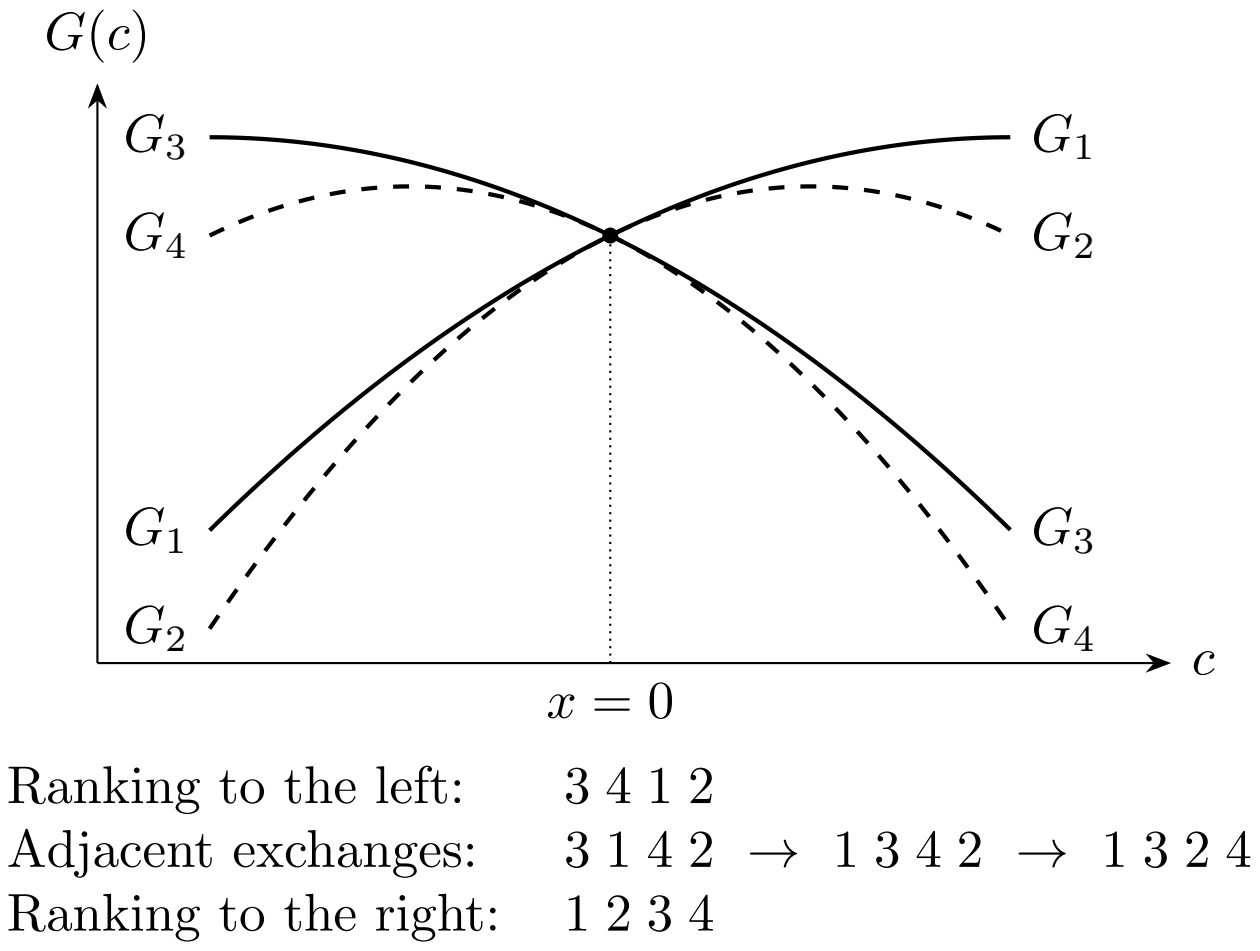

For example, Figure~\ref{fig:multiple-intersection-example}
shows four gains with the same value at $x=0$. The pairs
$(1,2)$ and $(3,4)$ are tangent, while the other four pairs
cross. The ranking changes from $(3,4,1,2)$ to $(1,2,3,4)$.
Although some crossing pairs are not initially adjacent,
four adjacent exchanges suffice to obtain the new ranking.
Neither tangent pair is exchanged.

The right-hand ranking within a tied block is determined by
the descending lexicographic order of
\[
\bigl(G_i'(x),-w_i\bigr),\qquad i\in\mathcal B_y(x),
\]
with ties broken by the fixed index rule. This follows from
$G_i(x+h)=G_i(x)+hG_i'(x)-w_ih^2$ for sufficiently small
$h>0$. We can therefore update the ranking by applying
insertion sort to the current block, using this comparison
rule directly.

\begin{lemma}[Ranking updates at an intersection]
\label{lem:multiple-intersection-exchanges}
At an intersection coordinate $x$, each tied block occupies
consecutive positions in the rankings immediately to the left
and right of $x$. Insertion sort using the right-hand comparison
transforms the left ranking into the right ranking by adjacent
exchanges. Each crossing pair is exchanged exactly once, and
no tangent or identical pair is exchanged.
\end{lemma}

\begin{proof}
By continuity, a gain outside a tied block cannot lie between
its members arbitrarily close to $x$ on either side, since it
would then have the same value at $x$. Thus each block occupies
consecutive positions. Gains in different blocks have distinct
values at $x$ and retain their relative order near $x$.
Within a block, \eqref{eq:right-difference-expansion} and
\eqref{eq:left-difference-expansion} imply that a pair reverses
its relative order if and only if it is a crossing pair.
The inversions of the left ranking with respect to the right
ranking are therefore exactly the crossing pairs. Insertion
sort removes each inversion by one adjacent exchange and
never exchanges a pair that is not inverted.
\end{proof}

In particular, if a tied block consists of only two crossing
gains, they are adjacent and a single exchange suffices.
The same rule applies to blocks of any size, without a separate
case for simultaneous intersections or tangencies.
Each pair of nonidentical gains has at most two intersections,
so the total number of adjacent exchanges over $[v_a,v_b]$
is at most $2\binom{m}{2}=O(m^2)$.

\subsection{Updating the top-$t$ quadratic}
\label{subsec:unchanged-top-t}

For $t=1,\ldots,m$, let $\mathcal T_t(c)$ be the set of indices
of the $t$ largest gains at $c$. Write
\[
F_t(c)=\sum_{i\in\mathcal T_t(c)}G_i(c)
      =\sum_{j=1}^t G_{[j]}(c).
\]
By \eqref{eq:interval-top-gain}, our task is to maximize
$F_t$ over $[v_a,v_b]$ for every $t$.

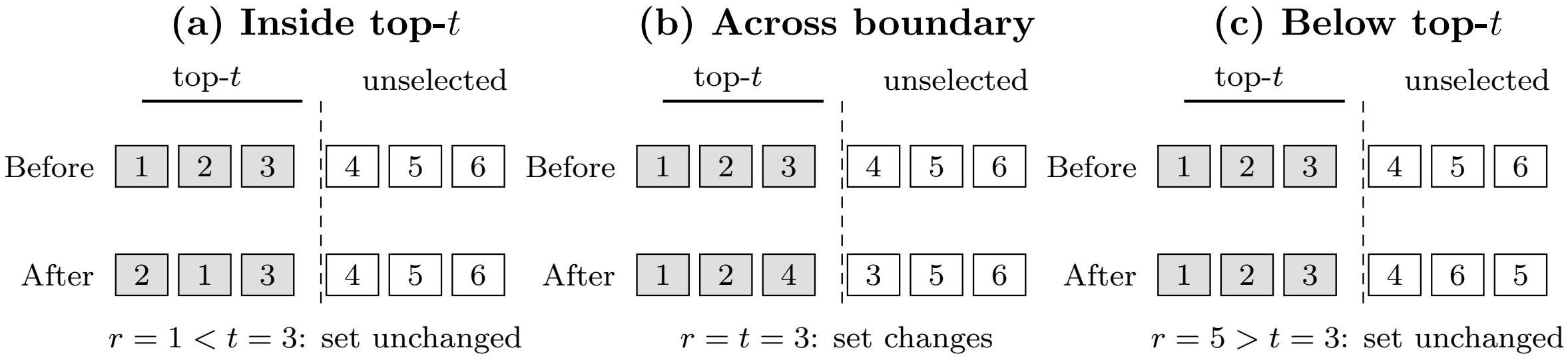
\begin{figure}[tbp]
\centering
\resizebox{\textwidth}{!}{%
\begin{tikzpicture}[
  >=Stealth,
  font=\scriptsize,
  cell/.style={draw,minimum width=0.48cm,minimum height=0.38cm,inner sep=0pt},
  selected/.style={cell,fill=gray!25},
  unselected/.style={cell,fill=white},
  paneltitle/.style={font=\small\bfseries}
]
\begin{scope}
  \node[paneltitle] at (2.15,2.85) {(a) Inside top-$t$};
  \node[anchor=east] at (0.25,1.55) {Before};
  \node[anchor=east] at (0.25,0.55) {After};
  \node at (1.15,2.35) {top-$t$};
  \node at (3.25,2.35) {unselected};
  \draw[thick] (0.55,2.15)--(2.03,2.15);
  \draw[densely dashed] (2.20,2.15)--(2.20,0.25);
  \foreach \x/\lab in {0.55/1,1.13/2,1.71/3}
    \node[selected] at (\x,1.55) {\lab};
  \foreach \x/\lab in {2.49/4,3.07/5,3.65/6}
    \node[unselected] at (\x,1.55) {\lab};
  \foreach \x/\lab in {0.55/2,1.13/1,1.71/3}
    \node[selected] at (\x,0.55) {\lab};
  \foreach \x/\lab in {2.49/4,3.07/5,3.65/6}
    \node[unselected] at (\x,0.55) {\lab};
  \node at (2.15,-0.05) {$r=1<t=3$: set unchanged};
\end{scope}
\begin{scope}[xshift=4.8cm]
  \node[paneltitle] at (2.15,2.85) {(b) Across boundary};
  \node[anchor=east] at (0.25,1.55) {Before};
  \node[anchor=east] at (0.25,0.55) {After};
  \node at (1.15,2.35) {top-$t$};
  \node at (3.25,2.35) {unselected};
  \draw[thick] (0.55,2.15)--(2.03,2.15);
  \draw[densely dashed] (2.20,2.15)--(2.20,0.25);
  \foreach \x/\lab in {0.55/1,1.13/2,1.71/3}
    \node[selected] at (\x,1.55) {\lab};
  \foreach \x/\lab in {2.49/4,3.07/5,3.65/6}
    \node[unselected] at (\x,1.55) {\lab};
  \foreach \x/\lab in {0.55/1,1.13/2,1.71/4}
    \node[selected] at (\x,0.55) {\lab};
  \foreach \x/\lab in {2.49/3,3.07/5,3.65/6}
    \node[unselected] at (\x,0.55) {\lab};
  \node at (2.15,-0.05) {$r=t=3$: set changes};
\end{scope}
\begin{scope}[xshift=9.6cm]
  \node[paneltitle] at (2.15,2.85) {(c) Below top-$t$};
  \node[anchor=east] at (0.25,1.55) {Before};
  \node[anchor=east] at (0.25,0.55) {After};
  \node at (1.15,2.35) {top-$t$};
  \node at (3.25,2.35) {unselected};
  \draw[thick] (0.55,2.15)--(2.03,2.15);
  \draw[densely dashed] (2.20,2.15)--(2.20,0.25);
  \foreach \x/\lab in {0.55/1,1.13/2,1.71/3}
    \node[selected] at (\x,1.55) {\lab};
  \foreach \x/\lab in {2.49/4,3.07/5,3.65/6}
    \node[unselected] at (\x,1.55) {\lab};
  \foreach \x/\lab in {0.55/1,1.13/2,1.71/3}
    \node[selected] at (\x,0.55) {\lab};
  \foreach \x/\lab in {2.49/4,3.07/6,3.65/5}
    \node[unselected] at (\x,0.55) {\lab};
  \node at (2.15,-0.05) {$r=5>t=3$: set unchanged};
\end{scope}
\end{tikzpicture}
}
\caption{Effect of an adjacent exchange on a fixed top-$t$ set
(shown for $t=3$). An exchange within the first $t$ ranks changes
their order but not their membership. An exchange across ranks
$t$ and $t+1$ changes the top-$t$ set. An exchange below rank $t$
does not affect it.}
\label{fig:top-t-boundary}
\end{figure}

Consider an exchange of the gains $G_i$ and $G_j$ at ranks
$r$ and $r+1$, with $G_i$ initially above $G_j$.
For $t<r$, neither gain belongs to the top-$t$ set.
For $t>r$, both gains belong to it. Thus only the top-$r$
set changes, replacing $i$ with $j$; see
Figure~\ref{fig:top-t-boundary}. In particular, only one
quadratic needs to be updated per exchange.

Let $(W_t,B_t,C_t)$ be the coefficients of the current
quadratic $-W_tc^2+2B_tc+C_t$, computed as in
\eqref{eq:baseline-coefficients}. The exchange at rank $r$
updates only the coefficients for $t=r$:
\begin{equation}
\label{eq:prefix-coefficient-update}
\begin{aligned}
W_r^{\mathrm{new}}&=W_r^{\mathrm{old}}-w_i+w_j,\\
B_r^{\mathrm{new}}&=B_r^{\mathrm{old}}-w_iv_i+w_jv_j,\\
C_r^{\mathrm{new}}&=C_r^{\mathrm{old}}
 -(a_i-w_iv_i^2)+(a_j-w_jv_j^2).
\end{aligned}
\end{equation}
Each update takes $O(1)$ operations.

There is no need to maximize $F_t$ separately on every
ranking interval. As long as the top-$t$ set does not change,
its quadratic representation remains valid across consecutive
ranking intervals. We therefore keep, for each $t$, the left
endpoint $\ell_t$ of its current piece, the three coefficients
$(W_t,B_t,C_t)$, and the best value $M_t$ found so far, together
with a maximizing center $c_t$.

Suppose the next exchange at rank $r$ occurs at coordinate $x$.
Before changing the coefficients, we maximize the old quadratic
over $[\ell_r,x]$. As in the direct scan, the maximum is attained at
\begin{equation}
\label{eq:merged-clipped-center}
\widehat c=\min\left\{x,\max\left\{\ell_r,\frac{B_r}{W_r}\right\}\right\},
\end{equation}
with value
\begin{equation}
\label{eq:merged-interval-maximum}
Q=-W_r\widehat c^{\,2}+2B_r\widehat c+C_r.
\end{equation}
If $Q>M_r$, record $M_r=Q$ and $c_r=\widehat c$.
We then exchange the gains, update the coefficients by
\eqref{eq:prefix-coefficient-update}, and set $\ell_r=x$.
No other prefix is evaluated or updated. After the final
intersection, evaluate each remaining quadratic on
$[\ell_t,v_b]$ in the same way. The interval costs are then
\begin{equation}
\label{eq:merged-interval-cost}
H_{a,b}(t)=A_{a,b}-M_t,\qquad t=1,\ldots,m.
\end{equation}

When several exchanges at the same coordinate affect the same
prefix, the later exchanges evaluate a zero-length interval
$[x,x]$. This is valid: every intermediate ranking has the
same top-$t$ gain sum at $x$, since only gains of equal value
at $x$ are exchanged.

\subsection{Accelerated scan and its complexity}
\label{subsec:adjacent-exchange-algorithm}

We now combine the ranking updates and the quadratic updates
in a single scan of the ordered intersection records.
To identify the tied blocks at a coordinate $x$, we regard
its records $(x,i,j)$ as edges of a graph on the
participating indices.
The connected components are precisely the tied blocks that
contain at least two nonidentical gains. Indeed, every pair
of nonidentical functions in such a block has a record, and
identical copies are connected through any nonidentical member
of that block. The current ranking and its inverse give the
consecutive rank range of each component.

\begin{algorithm}[tbp]
\caption{Accelerated scan on $[a,b]$ for all retention counts}
\label{alg:accelerated-scan}
\begin{enumerate}
\item Compute $A_{a,b}$. If $v_a=v_b$, use the constant-domain
case of Algorithm~\ref{alg:baseline-scan} and return.
\item Generate the intersection records $(x,i,j)$ for all
nonidentical pairs in $[a,b]$ with $v_a<x<v_b$.
Sort the records by $x$, keeping equal coordinates together.
\item Initialize the ranking immediately to the right of $v_a$
using descending lexicographic order of
\[
\bigl(G_i(v_a),G_i'(v_a),-w_i\bigr),
\]
with the fixed index rule for ties. Store the ranking and its
inverse. Initialize all prefix coefficients by
\eqref{eq:baseline-coefficients}, and set
$\ell_t=v_a$, $M_t=-\infty$, and $c_t=v_a$ for $t=1,\ldots,m$.
\item For each distinct intersection coordinate $x$, in increasing
order, identify the tied blocks from its records. Within each block,
apply insertion sort using the right-hand comparison
$(G_i'(x),-w_i)$ and the fixed index rule. For each adjacent
exchange at ranks $r,r+1$:
\begin{enumerate}
\item Evaluate the old top-$r$ quadratic over $[\ell_r,x]$
using \eqref{eq:merged-clipped-center} and
\eqref{eq:merged-interval-maximum}. If $Q>M_r$, record
$M_r=Q$ and $c_r=\widehat c$.
\item Exchange the gains, update the ranking and its inverse,
update $(W_r,B_r,C_r)$ by \eqref{eq:prefix-coefficient-update},
and set $\ell_r=x$.
\end{enumerate}
\item For each $t$, evaluate its final quadratic over
$[\ell_t,v_b]$ by the same clipped-mean formula, and update
$M_t$ and $c_t$ if the value improves.
\item Return $H_{a,b}(t)=A_{a,b}-M_t$ and the realizing
center $c_t$ for each $t=1,\ldots,m$.
\end{enumerate}
\end{algorithm}

\begin{proposition}[Complexity of the accelerated scan]
\label{prop:accelerated-complexity}
For an index interval of length $m$,
Algorithm~\ref{alg:accelerated-scan} computes all $m$ interval
costs exactly in $O(m^2\log(2m))$ operations, including
arithmetic operations, exact comparisons and quadratic-root
operations. Given the ordered intersection records, the scan
requires $O(m^2)$ operations.
\end{proposition}

\begin{proof}
Lemma~\ref{lem:multiple-intersection-exchanges}
ensures that the scan maintains the correct ranking on every
ranking interval. Each prefix quadratic is evaluated whenever
its selected set changes, and once more at the end. These
pieces cover $[v_a,v_b]$ for each $t$. Intermediate rankings at
an intersection give the same gain sum at that coordinate.
Hence $M_t=\max_{c\in[v_a,v_b]}F_t(c)$, and the returned costs
are exact by \eqref{eq:interval-top-gain}.

To bound the computational cost, first note that there are
$O(m^2)$ intersection records. Generating and sorting them takes
$O(m^2\log(2m))$ operations. The initial ranking and prefix
coefficients cost $O(m\log(2m))$ operations.

We next bound the cost of processing the ordered records.
Consider a tied block of size $q$ with $e$ intersection
records and $s$ crossing pairs.
Its graph is connected, so $q\le e+1$. Building adjacency
lists, finding the components and locating their rank ranges
takes $O(e+q)$ operations per block, using arrays indexed by
the gains and resetting only entries touched at the current
coordinate. Insertion sort takes $O(q+s)$ operations because
each inversion is a crossing pair. Every exchange evaluates
and updates one prefix in $O(1)$ operations. Since $s\le e$
and $q\le e+1\le 2e$, the total work per block is $O(e)$.
Summing over all blocks and coordinates gives $O(m^2)$
operations, because there are at most $2\binom m2$ records.
The final prefix evaluations take $O(m)$ operations.

Consequently, the scan with ordered records costs $O(m^2)$,
and including intersection generation and sorting gives
$O(m^2\log(2m))$. The case $v_a=v_b$ costs only
$O(m\log(2m))$ operations.
\end{proof}

The acceleration removes repeated sorting of the gains within
an index interval. Intersection records are still generated
and sorted separately for each $[a,b]$. The next section
removes this remaining duplication across index intervals.

\section{Shared intersection list and overall complexity}
\label{sec:complexity}

Section~\ref{sec:accelerated-scan} explains how to scan
an interval once its intersection records are ordered.
Applied independently to every $[a,b]$, however, the
algorithm would still sort almost the same pairwise
intersections many times. We next remove this duplication
across different original-index intervals.

\subsection{One global intersection list}
\label{subsec:global-intersection-list}

The gain function $G_i$ in \eqref{eq:retention-gain}
depends only on $(v_i,w_i,a_i)$. Consequently, the
intersection points of $G_i$ and $G_j$ depend only on
$i$ and $j$: they do not change when we choose a
different enclosing interval $[a,b]$ or a different
retention count $t$.

We can therefore construct a \emph{global intersection
list} using all $p$ gain functions. For every
$1\le i<j\le p$ with $G_i\not\equiv G_j$, compute all
intersection points $x$ satisfying
$G_i(x)=G_j(x)$ and lying in $(v_1,v_p)$, and store
a record $(x,i,j)$ for each. Sort all records once by
increasing $x$, keeping records with the same first
coordinate together. Because any pair has at most two
intersection points, the global list contains
$O(p^2)$ records and takes $O(p^2\log(2p))$ operations
to construct and sort.

Now fix an original-index interval $[a,b]$. Its
interval-specific intersection list is exactly the
subsequence of global records satisfying
\begin{equation}
\label{eq:interval-intersection-filter}
a\le i<j\le b,\qquad v_a<x<v_b.
\end{equation}
The first condition keeps only pairs of gains belonging
to the interval; the second keeps only intersection
coordinates in its admissible center domain. Filtering
a sorted list preserves its order. Thus, the retained
records are already in the order required by
Algorithm~\ref{alg:accelerated-scan} and need not be
sorted again. The initial ranking of
$G_a,\ldots,G_b$ is still computed separately for each
interval, but every subsequent change is handled by
the adjacent exchanges of Section~\ref{sec:accelerated-scan}.

\subsection{Shared-list algorithm and preprocessing cost}

\begin{algorithm}[tbp]
\caption{Shared-list scan for all interval costs}
\label{alg:shared-intersection-scan}
\begin{enumerate}
\item For the $p$ original gain functions, generate all
pairwise intersection records with coordinates in
$(v_1,v_p)$ and sort the records once by their first
coordinate, retaining their function-pair indices.
\item For each $1\le a\le b\le p$, extract the records
satisfying \eqref{eq:interval-intersection-filter}.
If $v_a=v_b$, use the constant-interval case instead.
\item Apply Algorithm~\ref{alg:accelerated-scan} to the
extracted, already ordered records, skipping its intersection
generation and sorting step. Store $H_{a,b}(t)$
and a realizing center for every
$t=1,\ldots,b-a+1$.
\end{enumerate}
\end{algorithm}

\begin{proposition}[Cost of all interval costs]
\label{prop:shared-intersection-complexity}
Algorithm~\ref{alg:shared-intersection-scan} computes
$H_{a,b}(t)$ for all $1\le a\le b\le p$ and
$1\le t\le b-a+1$ exactly in $O(p^4)$ operations.
The table and its realizing centers require $O(p^3)$
storage.
\end{proposition}

\begin{proof}
The global intersection list costs
$O(p^2\log(2p))$ operations to construct and sort.
For any fixed $[a,b]$, reading and filtering this list
costs $O(p^2)$ operations; if $m=b-a+1$, the ordered
interval scan then costs $O(m^2)$ by
Proposition~\ref{prop:accelerated-complexity}. The
initial ranking, costing $O(m\log(2m))$, is included
in this bound. There are $p-m+1$ original-index
intervals of length $m$. Hence the total cost is bounded
by
\begin{align*}
&O(p^2\log(2p))
+\sum_{m=1}^p(p-m+1)\bigl[O(p^2)+O(m^2)\bigr]\\
&\hspace{28mm}=O(p^4).
\end{align*}
The complete cost table has
$\sum_{m=1}^p(p-m+1)m=O(p^3)$ entries.
Only the global intersection list and one interval's
ranking and intersection records need to be held in
working memory at any time, so the claimed storage
bound follows.
\end{proof}

The two accelerations reuse information at different
levels. Section~\ref{sec:accelerated-scan} reuses the
gain ranking as the center passes successive intersection
coordinates within a fixed $[a,b]$. The present section
reuses the already sorted intersection list across all
original-index intervals. This removes the logarithmic
factor from the total interval-preprocessing bound; it
does not claim that extracting the records for each
individual interval takes only $O(m^2)$ time.

\subsection{Overall complexity of the three algorithms}
\label{subsec:overall-complexity}

All three algorithms compute the same interval costs and differ only
in the work required to construct their table. Once that table is
available, they use the same dynamic program of Section~\ref{sec:dp}.
Table~\ref{tab:algorithm-complexity} summarizes their operation bounds.

\begin{table}[tbp]
\centering
\small
\caption{Operation bounds for the three exact algorithms. Here
$m=b-a+1$ is the length of a single interval, $p$ is the number of
observations, and $K$ and $U$ are the center and retention upper bounds.
The single-interval column includes all retention counts. The full-table
column includes preprocessing. For the
shared-list scan, it includes list filtering after global preprocessing.}
\label{tab:algorithm-complexity}
\setlength{\tabcolsep}{4pt}
\resizebox{\textwidth}{!}{%
\begin{tabular}{@{}lccc@{}}
\toprule
Algorithm & Single interval & Full $H$ table & Complete algorithm\\
\midrule
Direct scan & $O(m^3\log(2m))$ & $O(p^5\log(2p))$
 & $O(p^5\log(2p)+Kp^2U^2)$\\
Accelerated scan & $O(m^2\log(2m))$ & $O(p^4\log(2p))$
 & $O(p^4\log(2p)+Kp^2U^2)$\\
Shared-list scan & $O(p^2)$ & $O(p^4)$
 & $O(p^4+Kp^2U^2)$\\
\bottomrule
\end{tabular}}
\end{table}

\begin{theorem}[Overall operation bounds]
\label{thm:global-polynomial}
Under the assumptions of Section~\ref{sec:formulation}, the three
algorithms solve (P) exactly within the bounds in
Table~\ref{tab:algorithm-complexity}. An operation is an arithmetic
operation, an exact comparison, or a real-root operation for a
quadratic polynomial. Each algorithm uses $O(p^3+KpU)$ storage.
\end{theorem}

\begin{proof}
If $U=0$, the solution retains no observations and the cost is
$\sum_i a_i$. Otherwise, sorting the observations costs
$O(p\log(2p))$. There are $p-m+1$ original-index intervals of length $m$.

\emph{Direct scan.} Proposition~\ref{prop:baseline-complexity} gives
$O(m^3\log(2m))$ operations for one interval. Summing over lengths yields
\[
\sum_{m=1}^p(p-m+1)O(m^3\log(2m))=O(p^5\log(2p)).
\]

\emph{Accelerated scan.} Proposition~\ref{prop:accelerated-complexity}
gives $O(m^2\log(2m))$ operations for one interval, including local
intersection sorting. The full table costs
\[
\sum_{m=1}^p(p-m+1)O(m^2\log(2m))=O(p^4\log(2p)).
\]

\emph{Shared-list scan.} By Proposition~\ref{prop:shared-intersection-complexity},
constructing the global list costs $O(p^2\log(2p))$, and filtering and
scanning each of the $O(p^2)$ intervals costs at most $O(p^2)$.
The total is $O(p^4)$.

\emph{Common dynamic program.} Recurrence~\eqref{eq:dp-recurrence}
has $O(KpU)$ states, each considering at most $pU$ transitions.
Thus the dynamic program adds $O(Kp^2U^2)$ operations to each
interval-table bound. Exactness follows from
Proposition~\ref{prop:dp-correctness}. Backtracking and selecting the
top gains at the recorded centers costs at most $O(p\log(2p))$.
The interval table and its realizing centers use $O(p^3)$ storage,
the working lists use $O(p^2)$, and the DP states and predecessors
use $O(KpU)$. This proves all the stated bounds.
\end{proof}

In particular, the shared-list algorithm has operation bound $O(p^4)$
when $K$ is fixed and $O(p^5)$ in general, since $K,U\le p$.
By Propositions~\ref{cor:weighted-partial-clustering} and
\ref{cor:weighted-sparse-fusion}, weighted partial $k$-means and
weighted $\ell_0$-fusion projection both admit exact polynomial-time
algorithms.

\subsection{Rational input and bit complexity}

The operation bounds above are stated in the exact
real-arithmetic model specified in
Theorem~\ref{thm:global-polynomial}. We now consider
the binary encoding of rational input data and establish
a polynomial bit-time guarantee.

\begin{lemma}[Rationality of interval optima]
\label{lem:rational-interval-optima}
Suppose that the input data are rational. For any
index interval $[a,b]$ and
$1\le t\le b-a+1$, the maximum of the top-$t$
gain sum over $[v_a,v_b]$ is attained at a rational
weighted mean. More precisely, there exists a subset
$T^\star\subseteq\{a,\ldots,b\}$ with $|T^\star|=t$
such that
\[
c^\star=\frac{B_{T^\star}}{W_{T^\star}},
\qquad
\max_{c\in[v_a,v_b]}F_t(c)
=C_{T^\star}+\frac{B_{T^\star}^2}{W_{T^\star}},
\]
where
\[
W_T=\sum_{i\in T}w_i,\qquad
B_T=\sum_{i\in T}w_iv_i,\qquad
C_T=\sum_{i\in T}(a_i-w_iv_i^2).
\]
Consequently, every interval cost $H_{a,b}(t)$
is rational.
\end{lemma}

\begin{proof}
For any subset $T\subseteq\{a,\ldots,b\}$ with
$|T|=t$, its total gain is the strictly concave
quadratic
\[
\sum_{i\in T}G_i(c)
=-W_Tc^2+2B_Tc+C_T.
\]
Since all weights are positive, its unique maximizer is
the weighted mean $B_T/W_T$, which belongs to
$[v_a,v_b]$. Its maximum value is therefore
\[
C_T+\frac{B_T^2}{W_T}.
\]

The top-$t$ gain sum is the maximum of these quadratic
functions over all subsets of cardinality $t$.
Since there are finitely many such subsets, we may
interchange the two maximizations to obtain
\[
\begin{aligned}
\max_{c\in[v_a,v_b]}F_t(c)
&=\max_{c\in[v_a,v_b]}
  \max_{\substack{T\subseteq\{a,\ldots,b\}\\|T|=t}}
  \sum_{i\in T}G_i(c)\\
&=\max_{\substack{T\subseteq\{a,\ldots,b\}\\|T|=t}}
  \max_{c\in[v_a,v_b]}
  \sum_{i\in T}G_i(c)\\
&=\max_{\substack{T\subseteq\{a,\ldots,b\}\\|T|=t}}
  \left(C_T+\frac{B_T^2}{W_T}\right).
\end{aligned}
\]
Thus, an optimal subset $T^\star$ yields the stated
rational maximizing center and maximum gain.
Since $A_{a,b}$ is also rational,
\[
H_{a,b}(t)
=A_{a,b}-C_{T^\star}
-\frac{B_{T^\star}^2}{W_{T^\star}}
\]
is rational.

Moreover, let $c^\star$ be any maximizer of $F_t$
and let $T^\star$ be any top-$t$ subset at $c^\star$.
For every $c\in[v_a,v_b]$,
\[
\sum_{i\in T^\star}G_i(c)
\le F_t(c)
\le F_t(c^\star)
=\sum_{i\in T^\star}G_i(c^\star).
\]
Hence $c^\star$ also maximizes the quadratic
corresponding to $T^\star$, and therefore equals
$B_{T^\star}/W_{T^\star}$.
\end{proof}

\begin{proposition}[Polynomial bit-time solvability]
\label{prop:polynomial-bit-complexity}
For rational input data given in binary, each of the
direct, local accelerated, and shared-list algorithms,
combined with the dynamic program, computes an optimal
value and a realizing solution of (P) in polynomial
bit time.
\end{proposition}

\begin{proof}
Let $N$ denote the total binary encoding length of
the input data. We first consider the algebraic
quantities arising in the interval-cost algorithms.

Each pairwise intersection coordinate is a real root
of a polynomial of degree at most two with rational
coefficients. The coefficient bit lengths are
polynomial in $N$. Standard exact algorithms for
fixed-degree algebraic numbers allow these roots to
be isolated, compared, and tested for equality in
polynomial bit time. Evaluations of the gain functions
and their derivatives at these roots also involve
algebraic numbers of bounded degree and polynomial
bit length.

For the direct scan, an interior sample point can be
chosen as the midpoint of two consecutive intersection
coordinates. Since each endpoint is rational or
quadratic algebraic, such a midpoint has algebraic
degree at most four and polynomial bit length.
Consequently, the gain evaluations used to determine
the ranking on each interval, and the corresponding
exact comparisons, have polynomial bit cost.

The candidate maximum on a ranking interval is
obtained by evaluating a quadratic with rational
coefficients at either its rational weighted mean or
an endpoint of the interval. Each candidate score
therefore has algebraic degree at most two and
polynomial bit length. Comparisons between candidate
scores involve algebraic numbers of degree at most
four and can also be performed in polynomial bit
time. The accelerated scans require no higher-degree
algebraic operations: their right-hand rankings are
determined by comparisons of $G_i'(x)$ and the
rational coefficients $-w_i$ at the intersection
coordinates $x$.

We next consider the interval costs themselves.
By Lemma~\ref{lem:rational-interval-optima}, every
$H_{a,b}(t)$ is rational. More specifically, its
value can be expressed using
\[
A_{a,b},\qquad W_T,\qquad B_T,\qquad C_T
\]
for some subset $T\subseteq\{a,\ldots,b\}$.
These quantities are formed from sums of at most
$p$ products of input rationals. Their bit lengths,
and hence the bit length of every interval cost,
are polynomial in $N$.

Finally, every finite candidate in the dynamic
program is a sum of at most $K\le p$ interval costs.
Its bit length is therefore polynomial in $N$.
The dynamic program performs only polynomially many
additions and exact comparisons of rational numbers,
by Theorem~\ref{thm:global-polynomial}. Thus, all
finite DP values and their comparisons have
polynomial bit complexity.

Backtracking recovers the selected intervals and
their retention counts. For each selected interval,
a top-$t$ subset can be recovered by exact comparisons
of its gains at a maximizing center. By the last
part of Lemma~\ref{lem:rational-interval-optima},
this center equals the rational weighted mean of
the recovered subset. Hence the realizing centers
and the resulting solution can also be represented
with polynomial bit length.

Combining these bounds with the polynomial operation
counts in Theorem~\ref{thm:global-polynomial}
establishes polynomial bit-time solvability.
\end{proof}
\section{Numerical experiments}
\label{sec:numerical-experiments}

We examine the numerical accuracy and computational cost of the proposed
algorithms at two levels. First, we compare the direct scan of
Section~\ref{sec:exact-scan}, the interval-by-interval accelerated scan of
Section~\ref{sec:accelerated-scan}, and the shared-list algorithm of
Section~\ref{sec:complexity} for computing all $H_{a,b}(t)$.
Second, we use the shared-list costs in the dynamic program of
Section~\ref{sec:dp} and compare the resulting global solutions with
independent exhaustive enumeration and mixed integer optimization.

\paragraph{Data generation.}
For the random timing instances, we sample $p$ distinct integers
$z_i$ without replacement from $\{-256,\ldots,256\}$ and sort
$v_i=z_i/64$. The weights $w_i$ are independently sampled from
$\{1,\ldots,9\}$. We consider three settings:
\emph{Partial} for weighted partial $k$-means, where observations may be excluded subject to the prescribed retention bounds, with $a_i=0$;
\emph{Individual} for arbitrary exclusion costs, with
$a_i=A_i/4096$ and $A_i$ sampled uniformly from the integers in $[-1024,8192]$; and
\emph{Fusion} for weighted sparse-fusion projection, with $a_i=w_iv_i^2$. Within each replicate, the three settings use the same observations and weights, and all competing algorithms receive identical inputs.
All algorithms are implemented in C++17 and run on
a single logical CPU core of an Intel Xeon Platinum 8573C. Data generation, program startup, file input or output, and independent validation are excluded
from the reported running times. 

\subsection{Computing all interval costs}
\label{subsec:numerical-interval}

The three implementations return $H_{a,b}(t)$ and a realizing center
for every $1\le a\le b\le p$ and $1\le t\le b-a+1$.
\emph{Direct} regenerates the pairwise intersections in each original-index
interval and sorts all its gains afresh on every ranking interval.
\emph{Local} (accelerated scan) also constructs and sorts intersections separately for each
original-index interval, but maintains the ranking by adjacent exchanges
and evaluates a prefix quadratic only when its selected set changes.
\emph{Global} (shared-list scan) constructs one sorted intersection list for all observations
and extracts the ordered records needed by each interval before applying
the same adjacent-exchange scan. Both accelerated scans use the clipped
weighted mean on each interval where the top-$t$ set is unchanged.

\paragraph{Accuracy.}
We computed independent reference costs by enumerating every nonempty
retained subset within each original-index interval and fitting its
weighted mean using rational arithmetic. The tests comprised 36 random
inputs with $p=6,\ldots,10$ and eight deterministic inputs designed to
include simultaneous intersections, tangencies, identical gains,
constant center domains, and the common intersection at zero in the
Fusion setting. All three scans agreed with the reference on all 4,491
interval/count checks. The largest absolute cost discrepancy was $6.94\times10^{-18}$; recomputing the original loss at the returned
centers gave a largest discrepancy of $5.69\times10^{-14}$. All methods also agreed, to the prescribed numerical tolerance, on every entry of the full interval tables in the larger timing experiments.

\begin{figure}[!htbp]
\centering
\includegraphics[width=\textwidth]{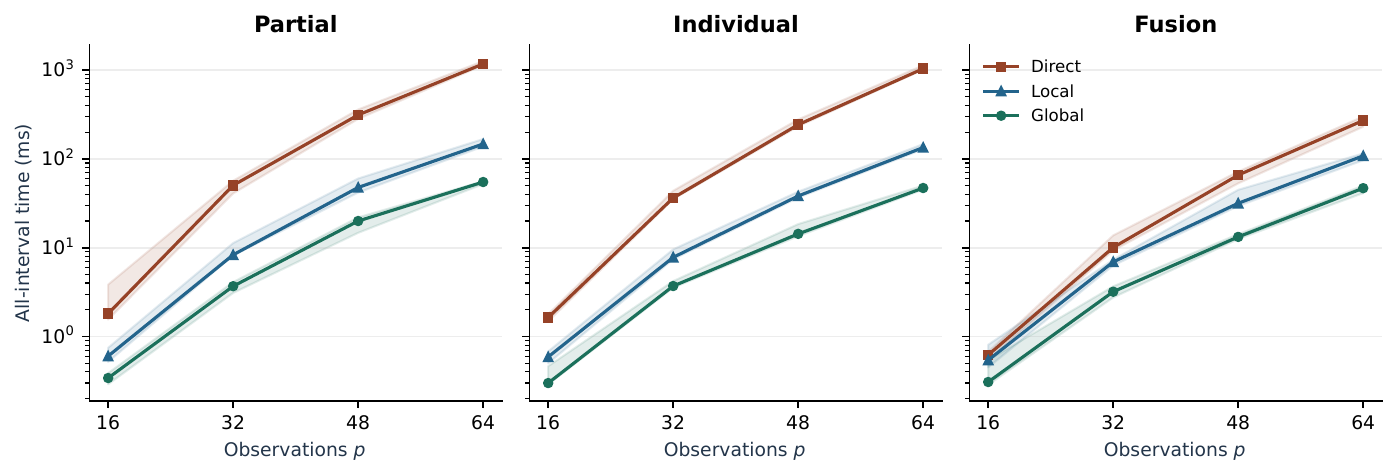}
\caption{Time to compute all interval costs and their realizing centers.
Direct, Local, and Global are compared under the three exclusion-cost
settings. Curves show medians over five paired instances; shaded regions
span the observed times. The vertical axis is logarithmic.}
\label{fig:interval-scaling}
\end{figure}

\paragraph{Running time.}
Figure~\ref{fig:interval-scaling} reports the time required to compute
the entire interval-cost table for $p\in\{16,32,48,64\}$.
Each point is the median over five paired instances, and the shaded
ranges show the five observed times. Table~\ref{tab:interval-runtime64}
summarizes the largest tested size. At $p=64$, each method computes
45,760 interval/count costs over 2,080 original-index intervals. Speedups are computed for each paired instance, and the reported values are their medians.

\begin{table}[!htbp]
\centering\small
\caption{All-interval preprocessing at $p=64$ (milliseconds).
Times are medians over five paired instances; D/L, L/G, and D/G are
medians of within-instance speedup ratios.}
\label{tab:interval-runtime64}
\setlength{\tabcolsep}{5pt}
\begin{tabular}{@{}lrrrrrr@{}}
\toprule
Family & Direct & Local & Global & D/L & L/G & D/G\\
\midrule
Partial    & 1173.89 & 147.33 & 54.92 & 7.86 & 2.83 & 21.37\\
Individual & 1038.81 & 134.35 & 47.03 & 7.73 & 2.76 & 21.61\\
Fusion     &  270.99 & 108.31 & 46.83 & 2.41 & 2.31 &  5.75\\
\bottomrule
\end{tabular}
\end{table}

The phase timings explain the two accelerations. For Partial at $p=64$,
the median scanning time decreased from $1049.19$ ms for Direct to
$32.57$ ms for Local: maintaining the ranking avoids repeated sorting
within each original-index interval. Local nevertheless spent
$54.95$ ms generating intersections and $60.86$ ms sorting them.
Global reduced these two components to $0.35$ and $0.19$ ms,
respectively, by sharing a single ordered list; filtering that list
across intervals took $24.01$ ms. The smaller speedup for Fusion is
consistent with its special intersection pattern: many gains intersect
at $c=0$, so Direct encounters substantially fewer distinct ranking
regions, whereas the accelerated scans still process the pairs in
the corresponding simultaneous batch.

\subsection{Solving the full problem by dynamic programming}
\label{subsec:numerical-dp}

We next combine Global with the recurrence~\eqref{eq:dp-recurrence},
including the empty-retained-set comparison of
Proposition~\ref{prop:dp-correctness} when $L=0$.
The resulting algorithm returns both the optimal value and a realizing
retained set and center assignment.

\paragraph{Independent validation.}
For 38 small instances, we enumerated retained subsets and their
\emph{unrestricted} partitions into at most $K$ nonempty groups,
without imposing the interval structure used by the dynamic program.
Every group was fitted at its rational weighted mean. Across 41,725
feasible subset/partition combinations, the DP optimum agreed with
the independent rational optimum for all 38 instances. Re-evaluating
the original loss from the recovered assignments gave the same result.
The test cases include exact and upper-bounded exclusion counts,
negative exclusion costs, an empty optimal retained set, $U=0$,
unused centers, and $K\ge U$.

\paragraph{Mixed-integer benchmark.}
We also compared the complete DP with a separate continuous-center
mixed-integer linear formulation of~\eqref{eq:unified-P}.
It uses binary exclusion and assignment variables, continuous centers,
and standard linearization of the products of assignment variables and
centers. Weighted-mean constraints ensure that a nonempty cluster is
fitted at its optimal center. This formulation does not use the
$H_{a,b}(t)$ table or the ordering property of Section~\ref{sec:dp}.
We used HiGHS 1.8.0 through SciPy 1.17.0, with one thread and no
DP-derived starting solution. For each $p\in\{8,12,18\}$, we set
$K=2$ and $U=\lfloor3p/4\rfloor$; the lower retention bound is
$L=U$ for Partial, $L=\lfloor p/3\rfloor$ for Individual, and
$L=0$ for Fusion.

\begin{table}[tbp]
\centering\small
\caption{End-to-end DP versus the continuous-center MILP, with a
five-second MILP time limit. Each row summarizes three instances.
DP times include interval preprocessing and backtracking; MILP times
include model construction and solving. The last column is the median
solver-reported relative optimality gap.}
\label{tab:dp-milp}
\setlength{\tabcolsep}{4pt}
\begin{tabular}{@{}lrrrrr@{}}
\toprule
Family & $p$ & MILP optimal & DP (ms) & MILP (s) & Gap (\%)\\
\midrule
Partial    &  8 & 3/3 & 0.059 & 0.130 & 0.0\\
Partial    & 12 & 3/3 & 0.264 & 1.181 & 0.0\\
Partial    & 18 & 0/3 & 0.616 & 5.010 & 100.0\\
Individual &  8 & 3/3 & 0.088 & 0.156 & 0.0\\
Individual & 12 & 3/3 & 0.246 & 2.080 & 0.0\\
Individual & 18 & 0/3 & 1.324 & 5.016 & 87.1\\
Fusion     &  8 & 3/3 & 0.059 & 0.111 & 0.0\\
Fusion     & 12 & 3/3 & 0.161 & 1.004 & 0.0\\
Fusion     & 18 & 3/3 & 0.682 & 1.314 & 0.0\\
\bottomrule
\end{tabular}
\end{table}

As shown in Table~\ref{tab:dp-milp}, HiGHS certified
optimality within five seconds on 21 of the 27 instances. The other six instances, all with $p=18$ and Partial or Individual costs, terminated at the time limit with feasible solutions but without an optimality certificate. The reported optimality gaps reflect the difference between the incumbent objectives and the solver's lower
bounds, and do not directly measure the errors of the
feasible solutions. We therefore reran all nine instances
with $p=18$ using a 60-second time limit. All nine reached
certified optimality, and their optimal objectives agreed
with the DP values to within $1.01\times10^{-9}$. The
longest MILP run took $32.30$ seconds. 

\paragraph{Scaling of the complete algorithm.}
For weighted partial $k$-means, we fixed $K=3$ and retained exactly
$3p/4$ observations. Table~\ref{tab:dp-scaling} separates the cost
of constructing all $H_{a,b}(t)$ from that of the Bellman recurrence
and solution recovery. At $p=128$, the complete table contains
357,760 interval/count entries. Its median construction time was
$1.156$ seconds, while the DP processed over $21$ million feasible
transitions in $0.047$ seconds, for a median total time of
$1.205$ seconds.

\begin{table}[!htbp]
\centering\small
\caption{End-to-end weighted partial $k$-means with $K=3$ and
$L=U=3p/4$. Times in seconds are medians over three instances.
The transition count refers to finite-predecessor Bellman updates;
component medians need not sum to the total median.}
\label{tab:dp-scaling}
\setlength{\tabcolsep}{5pt}
\begin{tabular}{@{}rrrrrr@{}}
\toprule
$p$ & Retained & Transitions & $H$ (s) & DP (s) & Total (s)\\
\midrule
 32 & 24 &     81,728 & 0.00535 & 0.00029 & 0.00560\\
 64 & 48 &  1,316,064 & 0.09708 & 0.00326 & 0.10065\\
 96 & 72 &  6,679,776 & 0.57056 & 0.02260 & 0.59319\\
128 & 96 & 21,140,288 & 1.15564 & 0.04709 & 1.20486\\
\bottomrule
\end{tabular}
\end{table}

\begin{figure}[!htbp]
\centering
\includegraphics[width=\textwidth]{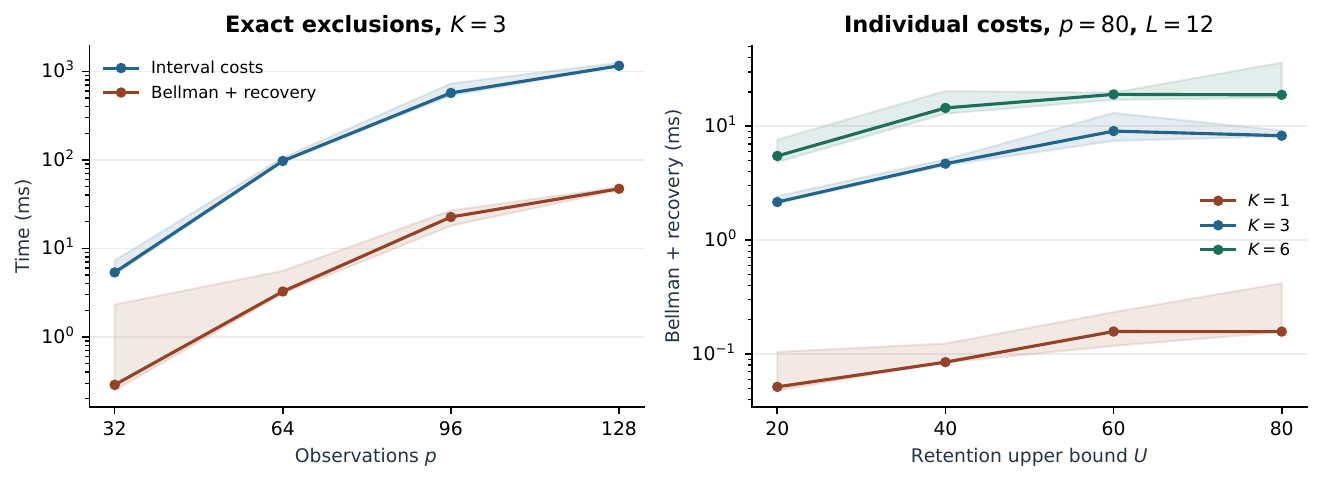}
\caption{Runtime of the global interval-cost preprocessing and
Bellman recurrence. Left: weighted partial $k$-means with $K=3$
and $L=U=3p/4$. Right: Bellman time for Individual costs at
$p=80$, $L=12$, and varying $K,U$. Lines show medians over
three inputs and shaded regions their observed ranges. Both
vertical axes are logarithmic.}
\label{fig:dp-scaling}
\end{figure}

Figure~\ref{fig:dp-scaling} also shows the effect of changing $K$
and $U$. For Individual costs at $p=80$ with $L=12$, the entire
$H$ table is recomputed for each fit, but its construction does not
depend on $K$ or $U$. By contrast, the DP work depends on the number
of admissible transitions: with $K=6$, increasing $U$ from $20$
to $80$ increased the median transition count from $1.73$ million
to $7.93$ million and the median DP time from $5.489$ to
$18.912$ ms. These timings illustrate separately the two terms
$O(p^4)$ and $O(Kp^2U^2)$ in Theorem~\ref{thm:global-polynomial}.

\FloatBarrier

\section{Conclusion}
\label{sec:conclusion}

We establish exact polynomial-time solvability of one-dimensional
weighted partial $k$-means with individual exclusion costs. The key
step is to compute the single-center interval costs by scanning the
intersections of quadratic retention gains, rather than enumerating
retained subsets. The accelerated scan and the shared-list scan
successively eliminate repeated ranking and intersection sorting.
As summarized in Table~\ref{tab:algorithm-complexity}, the latter
computes all interval costs in $O(p^4)$ operations and solves the
complete problem in $O(p^4+Kp^2U^2)$ operations. The same framework
also solves weighted $\ell_0$-fusion projection exactly. The numerical
experiments illustrate the computational benefits of both accelerations.

A direction for further improvement is to identify only the intersections
that change the set of the largest gains for the retention counts of
interest, without scanning the entire intersection list. Such a selective
scan could further reduce the interval-cost computation, especially
when only a restricted range of retention counts is required.

\section*{Statements and declarations}

\noindent\textbf{Competing interests:}
The authors declare that they have no competing interests.

\medskip
\noindent\textbf{Availability of data and materials:}
All numerical instances are generated according to
the procedures described in Section~\ref{sec:numerical-experiments}.
The C++17 code used in the numerical experiments is
available from the authors upon reasonable request.

\medskip
\noindent\textbf{Funding:}
This research was supported in part by the National
Natural Science Foundation of China (Grant Nos. 12231017
and 72293573). Jiayi Yu also acknowledges support from
the China Scholarship Council (Grant No. 202406340214).

\medskip
\noindent\textbf{Use of AI-assisted tools:}
Generative language models were used during manuscript
preparation to assist in identifying the connection
between the interval-cost optimization problem and
Onn's convex matroid optimization framework, and to
discuss the associated reformulation and complexity
analysis. The authors independently verified the
mathematical arguments and take full responsibility
for the final results.

\appendix
%

\section{A convex matroid formulation of the interval subproblem}
\label{app:convex-matroid}

We provide an alternative formulation of the interval subproblem
as a convex matroid optimization problem. This formulation is
obtained by eliminating the center for each fixed retained subset,
and provides a generic polynomial-time algorithm based on
Onn's convex matroid optimization theorem~\cite{Onn2003}.
Throughout this appendix, we fix an original-index interval
$[a,b]$ of length $m=b-a+1$ and a prescribed retention count
$t\in\{1,\ldots,m\}$.

\subsection{Eliminating the center}

Let
\[
\mathcal T_{a,b,t}
=
\left\{
T\subseteq\{a,\ldots,b\}: |T|=t
\right\}.
\]
Recall that
\[
A_{a,b}=\sum_{i=a}^b a_i,
\qquad
G_i(c)=a_i-w_i(v_i-c)^2.
\]
By the gain representation in Section~4,
\[
A_{a,b}-H_{a,b}(t)
=
\max_{T\in\mathcal T_{a,b,t}}
\max_{c\in[v_a,v_b]}
\sum_{i\in T}G_i(c).
\]

For any fixed $T\in\mathcal T_{a,b,t}$, define
\[
W_T=\sum_{i\in T}w_i,\qquad
B_T=\sum_{i\in T}w_iv_i,\qquad
C_T=\sum_{i\in T}(a_i-w_iv_i^2).
\]
Since $w_i>0$, we have $W_T>0$. Expanding the
quadratic gains gives
\[
\sum_{i\in T}G_i(c)
=
-W_Tc^2+2B_Tc+C_T.
\]
Its unique maximizer is the weighted mean
\[
c_T^\star=\frac{B_T}{W_T}.
\]
Moreover, since $v_a\leq v_i\leq v_b$ for all
$i\in T$, we have $c_T^\star\in[v_a,v_b]$.
Consequently,
\[
\max_{c\in[v_a,v_b]}
\sum_{i\in T}G_i(c)
=
C_T+\frac{B_T^2}{W_T}.
\]
It follows that
\begin{equation}
\label{eq:app-center-elimination}
A_{a,b}-H_{a,b}(t)
=
\max_{T\in\mathcal T_{a,b,t}}
\left\{
C_T+\frac{B_T^2}{W_T}
\right\}.
\end{equation}

Thus, the center can be eliminated explicitly, leaving
a discrete optimization problem over subsets of prescribed
cardinality.

\subsection{Convex matroid representation}

For each $i\in\{a,\ldots,b\}$, define the three-dimensional
vector
\[
q_i=
\begin{pmatrix}
w_i\\
w_iv_i\\
a_i-w_iv_i^2
\end{pmatrix}
\in\mathbb R^3.
\]
For a subset $T\subseteq\{a,\ldots,b\}$, write
\[
q(T)=\sum_{i\in T}q_i
=
\begin{pmatrix}
W_T\\
B_T\\
C_T
\end{pmatrix}.
\]
Define the function
\[
f(W,B,C)=C+\frac{B^2}{W},
\qquad W>0.
\]
Then \eqref{eq:app-center-elimination} becomes
\begin{equation}
\label{eq:app-convex-matroid}
A_{a,b}-H_{a,b}(t)
=
\max_{T\in\mathcal T_{a,b,t}} f(q(T)).
\end{equation}

We next verify that $f$ is convex on its domain. Its Hessian
is
\[
\nabla^2 f(W,B,C)
=
\begin{pmatrix}
\displaystyle\frac{2B^2}{W^3}
&
\displaystyle-\frac{2B}{W^2}
&0\\[6pt]
\displaystyle-\frac{2B}{W^2}
&
\displaystyle\frac{2}{W}
&0\\[6pt]
0&0&0
\end{pmatrix}.
\]
Equivalently,
\[
\nabla^2 f(W,B,C)
=
\frac{2}{W^3}
\begin{pmatrix}
B\\-W\\0
\end{pmatrix}
\begin{pmatrix}
B&-W&0
\end{pmatrix}
\succeq0.
\]
Therefore, $f$ is convex on the open half-space $W>0$.

For completeness, this domain restriction causes no difficulty
in applying Onn's theorem, which is stated for convex
functionals on $\mathbb R^3$. Indeed, let
\[
\mathcal P_t
=
\operatorname{conv}
\left\{
q(T):T\in\mathcal T_{a,b,t}
\right\}.
\]
Since all weights are positive, the first coordinate of every
point in $\mathcal P_t$ is bounded below by
\[
\underline W_t
=
\min_{T\in\mathcal T_{a,b,t}}W_T>0.
\]
Hence, $\mathcal P_t$ is a compact subset of the open
half-space $W>0$. Choose a compact convex neighborhood
$\mathcal D$ of $\mathcal P_t$ contained in this half-space.
A finite convex extension of $f$ to $\mathbb R^3$ can be
defined by
\[
\widetilde f(x)
=
\sup_{y\in\mathcal D}
\left\{
f(y)+\nabla f(y)^\top(x-y)
\right\},
\qquad x\in\mathbb R^3.
\]
Because $\mathcal D$ is compact and $f$ is continuously
differentiable on a neighborhood of $\mathcal D$,
$\widetilde f$ is finite and convex on $\mathbb R^3$.
Furthermore, the supporting-hyperplane inequality for convex
functions implies
\[
\widetilde f(x)=f(x),
\qquad x\in\mathcal D.
\]
Thus, this extension does not change the objective values
at any feasible aggregate vector $q(T)$.

Now consider the uniform matroid $U_{t,m}$ on the
$m$ elements indexed by $\{a,\ldots,b\}$. Its bases are
exactly the subsets of cardinality $t$:
\[
\mathcal B(U_{t,m})
=
\mathcal T_{a,b,t}.
\]
Assigning the vector weight $q_i\in\mathbb R^3$ to
element $i$, problem \eqref{eq:app-convex-matroid} is
precisely a three-dimensional convex matroid optimization
problem:
\[
\max_{T\in\mathcal B(U_{t,m})}
\widetilde f\left(\sum_{i\in T}q_i\right).
\]

We can therefore apply Onn's convex matroid optimization
theorem~\cite{Onn2003}. For a fixed dimension $d$, that
theorem solves the problem using
\[
O(m^{2d-1}\log(2m))
\]
real arithmetic operations and oracle queries. In our case,
$d=3$, yielding the bound
\begin{equation}
\label{eq:app-onn-complexity}
O(m^5\log(2m))
\end{equation}
for each prescribed retention count $t$.

More specifically, the zonotope used in Onn's construction is
generated by the pairwise differences of the element vectors:
\[
\mathcal Z
=
\sum_{a\leq i<j\leq b}
[-1,1](q_i-q_j)
\subseteq\mathbb R^3.
\]
Since this zonotope is generated by
$\binom{m}{2}=O(m^2)$ line segments in three dimensions,
it has $O(m^4)$ vertices. These vertices can be enumerated
within $O(m^4)$ arithmetic operations in fixed dimension.

The zonotope construction supplies a finite set of linear
functionals sufficient for optimizing an arbitrary convex
function of the aggregate vector over the matroid bases.
For each such functional $\alpha\in\mathbb R^3$, the
corresponding linear optimization problem over the uniform
matroid is
\[
\max_{T\in\mathcal T_{a,b,t}}
\sum_{i\in T}\alpha^\top q_i.
\]
It is solved by selecting the $t$ largest values of
$\alpha^\top q_i$, which requires
$O(m\log(2m))$ operations. Evaluating the convex objective
at the resulting aggregate vector requires only constant
additional work. Repeating this procedure over all
$O(m^4)$ zonotope vertices gives the bound
$O(m^5\log(2m))$.

This establishes a generic polynomial-time algorithm for
the fixed-retention-count interval subproblem.

\subsection{Relation to the gain-based formulation}

The convex matroid formulation above eliminates the center
first and then optimizes over the retained subset. Alternatively,
the two maximizations in the gain representation can be
interchanged, since they are taken over independent feasible
sets:
\[
\begin{aligned}
&\max_{T\in\mathcal T_{a,b,t}}
  \max_{c\in[v_a,v_b]}
  \sum_{i\in T}G_i(c)\\
&\qquad=
\max_{c\in[v_a,v_b]}
  \max_{T\in\mathcal T_{a,b,t}}
  \sum_{i\in T}G_i(c)\\
&\qquad=
\max_{c\in[v_a,v_b]}
  \sum_{j=1}^{t}G_{[j]}(c).
\end{aligned}
\]
The last expression is the top-$t$ gain formulation
developed in Section~4.

Thus, the two formulations are mathematically equivalent,
but expose different structures. Eliminating the center
produces a fixed-dimensional convex matroid optimization
problem, whereas maximizing over the retained subset first
leads to a parameterized ranking problem involving quadratic
gain functions. The latter structure is exploited by
the direct intersection-based scan in Section~4, which
computes all $m$ retention costs simultaneously in
$O(m^3\log(2m))$ operations.

\begingroup
\small
\bibliographystyle{spmpsci}
\bibliography{references}
\endgroup

\end{document}